\documentclass[12pt,reqno]{amsart}
\usepackage{amsmath,amsthm}
\usepackage{amssymb}
\usepackage[english]{babel}
\usepackage{times}
\usepackage[margin=1.2in]{geometry}
\usepackage{mathrsfs}
\usepackage{comment}

\usepackage{microtype}
\usepackage[hidelinks]{hyperref}
\hypersetup{pdftitle={Orthogonal powers and mixed moments in the Fock space},
	pdfauthor={Guanzhi Qi and Wei He},pdfsubject={Complex analysis and the moment problem}}

\usepackage{graphicx}
\usepackage{tikz}
\usetikzlibrary{automata,positioning}

\newtheorem{theorem}{Theorem}[section]
\newtheorem{lemma}[theorem]{Lemma}
\newtheorem{corollary}[theorem]{Corollary}
\numberwithin{equation}{section}
\newcommand{\C}{\mathbb C}
\newcommand{\T}{\mathbb T}
\newcommand{\F}{\mathcal F}
\newcommand{\E}{\mathcal E}
\newcommand{\J}{\mathcal J}
\newcommand{\I}{\mathcal I}
\newcommand{\ip}[2]{\langle #1,#2\rangle}
\newcommand{\norm}[1]{\lVert #1\rVert}
\newcommand{\dd}{\,d}
\newcommand{\coeff}[2]{[z^{#1}]#2}
\newcommand{\avg}{\frac{1}{2\pi}\int_0^{2\pi}}
\newcommand{\doi}[1]{\mbox{\href{https://doi.org/#1}{DOI~\nolinkurl{#1}}}}

\allowdisplaybreaks

\makeatletter\@addtoreset{equation}{section} \makeatother

\begin{document}
\title[Orthogonal powers in the Fock space]{Orthogonal powers and mixed moments\\ in the Fock space}

\author[G. Qi]{Guanzhi Qi}
\address{Guanzhi Qi: School of Mathematics, Southeast University,
  Nanjing, Jiangsu 211189, China.} \email{gzqi@seu.edu.cn}

\author[W. He]{Wei He}
\address{Wei He (corresponding author): School of Mathematics, Southeast University,
  Nanjing, Jiangsu 211189, China.} \email{hewei@seu.edu.cn}

\subjclass[2020]{Primary 30H20, Secondary 30D20, 44A60}
\keywords{Fock space, orthogonal powers, mixed moments, entire functions,
rotation invariance}

\begin{abstract}
Let $Z$ be a standard complex Gaussian. For a nonconstant entire
function $f$ with all powers in the Fock space, we prove that the
law of $f(Z)$ is rotation invariant if and only if $f$ is a monomial.
If the powers are pairwise orthogonal, these conditions are also
equivalent to finiteness of the zero set. We construct entire
functions $g$ for which the mixed moments
$\mathbb E[g(Z)^p\overline{g(Z)^q}]$, $p>q\geq1$, take arbitrary
prescribed values simultaneously. We determine the sharp range of
Gaussian weights for approximation with prescribed moments and
initial Taylor coefficients. In particular, transcendental functions
with orthogonal powers are dense among Fock functions vanishing at zero.
\end{abstract}

\maketitle

\section{Introduction}\label{sec:intro}

Rudin asked whether a bounded analytic function $h$ on the unit disk
whose powers $1,h,h^2,\ldots$ are pairwise orthogonal in $H^2$ must
be a constant multiple of an inner function. Sundberg~\cite{Sundberg}
and Bishop~\cite{Bishop} independently gave counterexamples.
For the Bergman space of the disk, Guo and Zheng
\cite[Theorem~1.1]{GuoZheng} proved that a nonconstant function
analytic on a neighborhood of the closed disk and having orthogonal
powers must be a monomial.

In Rudin's problem, orthogonality is equivalent to rotation invariance
of the distribution of the boundary values of $h$ with respect to
normalized arclength. To see this, let $\mu$ be a compactly supported
probability measure on $\C$ and let $\T$ denote the unit circle.
Rotation by $\zeta\in\T$ multiplies $\int w^p\bar w^q\dd\mu(w)$
by $\zeta^{p-q}$. Thus rotation invariance forces these moments
to vanish for $p\ne q$. Conversely, if they vanish, $\mu$ and each
of its rotations agree on all polynomials in $w,\bar w$. These
polynomials are uniformly dense in the continuous functions on
a closed disk containing the supports.

For measures of unbounded support, vanishing off-diagonal moments
need not imply rotation invariance.
Kr\'olak~\cite[Section~5]{Krolak} constructed nonradial measures
with diagonal mixed moments in the study of $q$-commutation relations.
We ask what happens when the measure is the law of $f(Z)$ for an
entire function $f$ and a standard complex Gaussian $Z$.

Let $dA$ denote Lebesgue area measure on $\C$. We write
\[
 d\gamma_\alpha(z)=\frac{\alpha}{\pi}e^{-\alpha |z|^2}\dd A(z),
 \qquad
 \F_\alpha^2=\mathcal O(\C)\cap L^2(\gamma_\alpha)
 \quad(\alpha>0).
\]
Write $\norm{\cdot}_\alpha$ for the norm of $\F_\alpha^2$ and omit the
subscript when $\alpha=1$. Put
\[
 \E=\{f\in\mathcal O(\C): f^n\in\F^2\text{ for every integer }n\geq1\}.
\]
A nonconstant $f\in\E$ has \emph{orthogonal powers} if
$1,f,f^2,\ldots$ are pairwise orthogonal in $\F^2$.
In particular, $f(0)=\ip{f}{1}=0$.

We take inner products linear in the first variable. For $f\in\E$
let $\mu_f=f_*\gamma$ be the law of $f(Z)$, where $Z$ has law
$\gamma=\gamma_1$. For nonnegative integers $p,q$ set
\[
 M_{p,q}(f)=\ip{f^p}{f^q}
 =\int_{\C} w^p\bar w^q\dd\mu_f(w).
\]
Rotation invariance of $\mu_f$ implies orthogonality of the powers.
Among functions with orthogonal powers, only monomials give
rotation-invariant distributions.

\begin{theorem}\label{thm:main}
Let $f$ be a nonconstant entire function with orthogonal powers in
$\F^2$. The following conditions are equivalent.
\begin{enumerate}
 \item[\normalfont (i)] $f(z)=cz^m$ for some $c\in\C\setminus\{0\}$ and integer $m\geq1$.
 \item[\normalfont (ii)] $f$ has only finitely many zeros.
 \item[\normalfont (iii)] For some $b\in\C$, the set $f^{-1}(b)$ is finite.
 \item[\normalfont (iv)] The measure $f_*\gamma$ is invariant under every rotation
 about the origin.
\end{enumerate}
\end{theorem}

Since \textup{(iii)} allows an omitted value, every transcendental
function with orthogonal powers assumes every complex value
infinitely often. The equivalence of \textup{(i)} and \textup{(iv)}
holds for every nonconstant $f\in\E$.

To construct transcendental solutions we prove a more general
interpolation theorem. Since $M_{p,0}(f)=f(0)^p$
and $M_{q,p}(f)=\overline{M_{p,q}(f)}$, we need only consider
$p>q\geq1$. We leave the diagonal moments free.
For a finite list $a=(a_0,\ldots,a_J)$ of complex numbers let
\[
 \J_\alpha(a)=\{g\in\F_\alpha^2:\coeff{j}{g}=a_j\ (0\leq j\leq J)\},
\]
where $\coeff{j}{g}$ denotes the coefficient of $z^j$ in $g$.
The moments always use $\gamma_1$. The parameter $\alpha$ controls
the norm of approximation.

\begin{theorem}\label{thm:interpolation}
Fix $\alpha>0$. Let $\I$ be a nonempty set of integer pairs
$p>q\geq1$ and put
$t=\min_{(p,q)\in\I}pq$. Fix any complex numbers $c_{p,q}$ for
$(p,q)\in\I$ and any finite list $a$ as above. Then
\[
 \{ f\in\E\cap\J_\alpha(a):
       M_{p,q}(f)=c_{p,q}\text{ for all }(p,q)\in\I\}
\]
is dense in $\J_\alpha(a)$ in the norm $\norm{\cdot}_\alpha$
if and only if $\alpha>1/\sqrt t$.
\end{theorem}

For the full set of pairs $p>q\geq1$ we have $t=2$. Thus at
$\alpha=1$ we can prescribe the entire array without any growth
condition on its entries. Taking all entries to be zero and using
a bounded test function to detect rotational symmetry gives the
following result.

\begin{theorem}\label{thm:approx}
Given $g\in\F^2$ with $g(0)=0$, an integer $J\geq0$ and
$\varepsilon>0$, there exists a transcendental entire function $f$
with orthogonal powers such that $\norm{f-g}<\varepsilon$ and
$f^{(j)}(0)=g^{(j)}(0)$ for $0\leq j\leq J$. One can require that
the image measure $f_*\gamma$ have no nontrivial rotational symmetry
about the origin.
\end{theorem}

For example, take $g(z)=z+z^2$ and $J=2$. Then $M_{2,1}(g)=2$,
whereas $M_{2,1}(f)=0$ for every approximant in
Theorem~\ref{thm:approx}. This discontinuity in the Fock norm
is central to the interpolation argument.

\section{Characterization of monomials}\label{sec:rigidity}

Polar integration followed by Cauchy--Schwarz gives
\begin{equation}\label{eq:coeff}
 \norm{g}_\alpha^2=\sum_{j\geq0}j!\,\alpha^{-j}|\coeff{j}{g}|^2,
 \qquad |g(z)|\leq \norm{g}_\alpha e^{\alpha|z|^2/2}.
\end{equation}
It follows that
\begin{equation}\label{eq:E}
 \E=\bigcap_{\alpha>0}\F_\alpha^2 .
\end{equation}
Indeed, applying \eqref{eq:coeff} to $f^n\in\F^2$ bounds $|f(z)|$ by
$\norm{f^n}^{1/n}e^{|z|^2/(2n)}$. For the converse, choose
$\alpha<1/n$ in the point evaluation bound for $f$.
Thus every nonconstant $f\in\E$ satisfies
\begin{equation}\label{eq:growth}
 \log M(R,f)=o(R^2),\qquad M(R,f)=\max_{|z|=R}|f(z)|.
\end{equation}

In $\F^2$ every monomial $cz^k$, $c\ne0$, $k\geq1$, has orthogonal
powers. The polynomial converse follows by comparing extreme degrees,
as in the Hardy space argument of Nakazi and Watanabe
\cite[Theorem~6]{NakaziWatanabe}. Indeed, if
$P(z)=\sum_{j=r}^d a_jz^j$ with $1\leq r<d$ and $a_ra_d\ne0$, then
the highest degree of $P^r$ is the lowest degree of $P^d$. Thus
\begin{equation}\label{eq:extreme}
 \ip{P^r}{P^d}=(rd)!\,a_d^r\overline{a_r^d}\ne0 .
\end{equation}

In Theorem~\ref{thm:main}, a monomial has a single zero and
a rotation-invariant image measure. Also, \textup{(ii)} gives
\textup{(iii)} with $b=0$. We prove the two remaining implications.

\begin{proof}[Proof of \textup{(iii)} $\Rightarrow$ \textup{(i)}]
Suppose that $f-b$ has only finitely many zeros, possibly none.
Factoring them out gives $f-b=P e^h$ for a nonzero polynomial $P$
and an entire function $h$. Set $U_R=\max_{|z|=R}\operatorname{Re}h(z)$.
Since $|P(z)|$ is comparable to $R^{\deg P}$ on $|z|=R$ for large $R$,
\eqref{eq:coeff} and \eqref{eq:E} give
$U_R\leq \alpha R^2/2+O_\alpha(1)$ for every $\alpha>0$.
As $U_R\geq\operatorname{Re}h(0)$, we have $U_R=o(R^2)$.
For $j\geq1$ the
$j$th Fourier coefficient of the nonnegative function
$U_R-\operatorname{Re}h(Re^{i\theta})$ gives
\[
  \tfrac12 R^j|\coeff{j}{h}|\leq U_R-\operatorname{Re}h(0).
\]
Consequently $h$ is affine. Absorbing a constant into $P$, write
$f-b=P e^{az}$. If $a=0$, then $f$ is a polynomial and
\eqref{eq:extreme} gives \textup{(i)}.

Suppose $a\ne0$. Choose an integer $q\geq1$ such that
$w=q\bar a$ satisfies $f(w)f'(w)\ne0$. This is possible since
$|P(q\bar a)e^{q|a|^2}|\to\infty$ and $P'+aP$ is a nonzero polynomial.
Write $P^q=\sum_{j=0}^{D}b_jz^j$ with $b_D\ne0$.
For every integer $p>q$, the function $(f-b)^q$ is a linear
combination of $1,f,\ldots,f^q$. Hence
\begin{equation}\label{eq:kernel}
 0=\ip{f^p}{(f-b)^q}
   =\sum_{j=0}^D\overline{b_j}\,(f^p)^{(j)}(w),
\end{equation}
where we used $\ip{u}{z^j e^{\bar w z}}=u^{(j)}(w)$, a consequence
of \eqref{eq:coeff}. For each $j$, the quotient
$(f^p)^{(j)}(w)/f(w)^p$ is a polynomial in $p$ of degree $j$ with
leading coefficient $(f'(w)/f(w))^j$. This follows by taking the
coefficient of $v^j$ in $(f(w+v)/f(w))^p$ and multiplying by $j!$.
Dividing \eqref{eq:kernel} by $f(w)^p$ now gives a nonzero polynomial
of degree $D$ vanishing at every integer $p>q$, a contradiction.
\end{proof}

\subsection*{Inverse branches and the image density}
We write $D(a,s)=\{w:|w-a|<s\}$. A finite asymptotic value of $f$
is a limit of $f(z)$ along a curve tending to infinity.
We use two standard facts about inverse functions
\cite[Proposition~1 and the corollary to Theorem~1]{Eremenko}.
An entire function of finite order has only finitely many finite
asymptotic values, by the Denjoy--Carleman--Ahlfors theorem.
Over a domain free of critical and asymptotic values, the restriction
of $f$ to its full inverse image is a covering.

\begin{lemma}\label{lem:analytic}
Let $(g_j)$ be a finite or countable family of univalent maps on
$D(a,s)$ whose images are pairwise disjoint and omit zero.
The function
\[
 H(w)=\frac1\pi\sum_j |g_j'(w)|^2e^{-|g_j(w)|^2}
\]
is real analytic near $a$.
\end{lemma}
\begin{proof}
Put $z_j=g_j(a)$ and $d_j=s|g_j'(a)|$. The Koebe one-quarter
theorem gives disjoint disks $D(z_j,d_j/4)$ omitting zero, so
$d_j\le4|z_j|$. The growth and distortion theorems for univalent
functions give, for $|w-a|<s/100$,
\[
 |g_j(w)-z_j|\leq d_j\frac{1/100}{(1-1/100)^2}\leq |z_j|/10,
 \qquad |g_j'(w)|\leq 2d_j/s .
\]
Hence $\operatorname{Re}(g_j(w)\overline{g_j(v)})\geq |z_j|^2/2$
for $w,v$ in this smaller disk. Moreover,
\[
 \sum_j d_j^2e^{-|z_j|^2/2}
 \leq \frac{16}{\pi}\sum_j\int_{D(z_j,d_j/4)}e^{-|z|^2/8}\dd A(z)
 <\infty,
\]
since $|z|\le2|z_j|$ in the $j$th disk. Consequently the series
\[
 \frac1\pi\sum_j g_j'(w)\overline{g_j'(v)}
                   \exp(-g_j(w)\overline{g_j(v)})
\]
converges normally and is holomorphic in the independent variables
$w,\bar v$. Restriction to $v=w$ proves the lemma.
\end{proof}

\begin{proof}[Proof of \textup{(iv)} $\Rightarrow$ \textup{(iii)}]
Assume that $\mu=\mu_f$ is rotation invariant. We show that
$f$ is a finite covering over the punctured plane. Recall that
$f(0)=0$.

\smallskip
\noindent\textit{Nonzero critical values.}
For each $a\ne0$, rotation invariance implies
\begin{equation}\label{eq:disk}
 \mu(D(a,t))=o(t)\qquad(t\downarrow0).
\end{equation}
Indeed, one can place at least $c_a/t$ disjoint rotated copies of
this disk in the annulus $\{w:\big||w|-|a|\big|<t\}$ for small $t$.
The annulus has mass tending to zero, since the level set
$\{z:|f(z)|=|a|\}$ has area zero. This last assertion follows from
local invertibility away from the discrete critical set.
If $f(z_0)=a$ with local multiplicity $k\ge2$, then
$D(z_0,c t^{1/k})\subset f^{-1}(D(a,t))$ for small $t$ and some
$c>0$. This gives $\mu(D(a,t))\geq c' t^{2/k}$, contradicting
\eqref{eq:disk}. All critical values therefore lie in $\{0\}$.

\smallskip
\noindent\textit{Analyticity away from zero.}
By \eqref{eq:growth}, $f$ has order at most two. Thus the set
$A_f$ of its asymptotic values in $\C$ is finite. On a disk avoiding $A_f\cup\{0\}$,
the covering property gives disjoint inverse branches whose images
omit zero. By change of variables and Lemma~\ref{lem:analytic}, $\mu$
has a real analytic density near the center of this disk.
Every nonzero point can be rotated to a point outside $A_f\cup\{0\}$.
Rotation invariance thus gives a real analytic density for $\mu$
in a neighborhood of every point of $\C\setminus\{0\}$.

\smallskip
\noindent\textit{Exclusion of nonzero asymptotic values.}
Suppose $a\in A_f\setminus\{0\}$ and take $0<s<\min(1,|a|)$ so that
$D=D(a,s)$ contains no other asymptotic value. Each component $W$
of $f^{-1}(D)$ containing an $a$-point maps biholomorphically onto
$D$. Indeed, $W\setminus f^{-1}(a)$ is connected, since we have
removed a discrete set from a plane domain. It is a component of
$f^{-1}(D\setminus\{a\})$ and hence covers
$D\setminus\{a\}$. A small loop about $a$ lifts to a closed loop near a regular
$a$-point in $W$. The generator of the fundamental group thus fixes
one point of the fiber. Its action is transitive by connectedness,
so the covering has one sheet. The local inverse extends it across
$a$.

Let $\Omega$ be the union of the remaining components, on which $f$
omits $a$. A curve tending to infinity with $f(z)\to a$ must
eventually lie in one component of $f^{-1}(D)$. That component
cannot map biholomorphically onto $D$, since its inverse is
continuous at $a$. Hence
\[
 \nu=f_*(\gamma|_\Omega)\quad\text{satisfies}\quad
 \nu(D(a,t))>0\qquad(0<t<s).
\]
Indeed, $\Omega\cap f^{-1}(D(a,t))$ is a nonempty open set. On $D$, the measure $\mu-\nu$ comes
from the biholomorphic components, so Lemma~\ref{lem:analytic} gives
it a real analytic density near $a$. Thus $\nu$ also has a real
analytic density there.

We now show that for every $N>0$,
\begin{equation}\label{eq:flat}
 \nu(D(a,t))=O_N(t^N)\qquad(t\downarrow0).
\end{equation}
Put $u(z)=\log(s/|f(z)-a|)$ on $\Omega$ and $u(z)=0$ elsewhere.
At every finite boundary point of $\Omega$ we have $|f-a|=s$.
Thus $u$ is continuous and nonnegative. It is harmonic on $\Omega$
and satisfies the submean inequality elsewhere since it vanishes
there. Hence $u$ is subharmonic on $\C$. By Jensen's formula for
$F=f-a$, with $F(0)=-a\ne0$, and \eqref{eq:growth},
\begin{align*}
 \avg u(Re^{i\theta})\dd\theta
 &\leq \avg \log^-|F(Re^{i\theta})|\dd\theta\\
 &\leq \log^+M(R,F)-\log|a|=o(R^2).
\end{align*}
Here $\log^- x=\max(0,-\log x)$. The Poisson bound on the disk
of radius $2R$ gives that $\max_{|z|\leq R}u(z)=o(R^2)$.
In particular $u(z)\leq |z|^2/N+C_N$ for every $N>0$.
For $z\in\Omega$ with $|f(z)-a|<t$, this forces
$|z|^2>N(\log(s/t)-C_N)$. The Gaussian tail identity
$\gamma\{|z|^2>x\}=e^{-x}$ for $x\ge0$ proves \eqref{eq:flat}.

A nonnegative real analytic density near $a$ either vanishes
identically there or has a first nonzero homogeneous Taylor term
of some degree $d$. In the latter case that term is nonnegative
and has positive integral over the unit disk. The disk mass is
then asymptotic to a positive constant times $t^{d+2}$.
The first case contradicts positivity on every small disk, and
the second contradicts \eqref{eq:flat}.
This excludes all nonzero asymptotic values.

\smallskip
\noindent\textit{The covering over the punctured plane.}
We have proved that
\[
 f:\C\setminus f^{-1}(0)\longrightarrow\C\setminus\{0\}
\]
is a covering. Its domain is connected because the zero set is
discrete.
If $m$ is the multiplicity of the zero at the origin, a small loop
around the origin in the source maps to a loop of winding number $m$.
The induced subgroup of $\pi_1(\C\setminus\{0\})\cong\mathbb Z$
therefore contains $m\mathbb Z$. The number of sheets equals the
index of this subgroup and is at most $m$.
In particular every nonzero value has only finitely many
preimages. This proves \textup{(iii)} and completes the proof of
Theorem~\ref{thm:main}.
\end{proof}

\section{Interpolation of mixed moments}\label{sec:interpolation}

We order the equations in Theorem~\ref{thm:interpolation} by the
product $pq$. The first lemma gives the continuity bound for each
moment. The second separates moments even when their indices
have the same product.

\subsection*{The continuity threshold}
\begin{lemma}\label{lem:continuous}
For $p>q\geq1$ and $0<\alpha\leq1/\sqrt{pq}$, $M_{p,q}$ extends
continuously from $\E$ to $\F_\alpha^2$. Its extension is nonconstant
on every $\J_\alpha(a)$.
\end{lemma}

\begin{proof}
We use the Fock space product inequality of Saitoh \cite{Saitoh}
and Burbea \cite[Theorem~5]{Burbea}. In the equal-weight case it reads
\begin{equation}\label{eq:prod}
 \norm{g_1\cdots g_k}_{k\alpha}
       \leq\prod_{i=1}^k\norm{g_i}_\alpha .
\end{equation}
Indeed, apply Cauchy--Schwarz to the coefficient of degree $D$
in the product, using
$$\sum_{d_1+\cdots+d_k=D}1/(d_1!\cdots d_k!)=k^D/D!,$$
and sum using \eqref{eq:coeff}.

For $u\in\F^2_{p\alpha}$ and $v\in\F^2_{q\alpha}$, write
$u_D=\coeff{D}{u}$ and $v_D=\coeff{D}{v}$. Since
$\alpha\sqrt{pq}\leq1$, Cauchy--Schwarz gives
\[
 \sum_{D\geq0}D!\,|u_Dv_D|
 \leq\sum_{D\geq0}\frac{\sqrt{D!}\,|u_D|}{(p\alpha)^{D/2}}
                    \frac{\sqrt{D!}\,|v_D|}{(q\alpha)^{D/2}}
 \leq \norm{u}_{p\alpha}\norm{v}_{q\alpha}.
\]
The continuous form $\sum_{D\geq0}D!\,u_D\overline{v_D}$ evaluated
at $u=f^p$ and $v=f^q$ therefore gives the desired extension by
\eqref{eq:prod}. On $\E$ this agrees with the integral by
\eqref{eq:coeff} and polarization.

Let $P$ be a polynomial with the prescribed coefficients. For $N>J$
the polynomial in $x,y,\bar x,\bar y$ given by
$M_{p,q}(P+xz^{qN}+yz^{pN})$ has coefficient $(pqN)!$ at
$x^p\bar y^q$. It is therefore nonconstant, as asserted.
\end{proof}

Taking a pair with $pq=t$ shows that for $\alpha\leq1/\sqrt t$ the
set in Theorem~\ref{thm:interpolation} lies in a proper closed subset
of $\J_\alpha(a)$. This proves the necessity of the strict inequality.

\subsection*{Changing one moment}
To change $M_{m,n}$ we add monomials of degrees $nK$ and $mK$.
Their $m$th and $n$th powers meet at degree $mnK$. The factorial
in the Fock norm allows the perturbation to be small while its
contribution to $M_{m,n}$ stays fixed.

Fix integers $m>n\geq1$ and put $T=mn$ and $\rho=T^{-1/2}$. For
$d\geq1$ define
\[
  h_d(z)=\left(\frac{e\rho}{d}\right)^{d/2}z^d,\qquad
  A_d=d!\left(\frac ed\right)^d ,
\]
and set $h_0=1$. By Stirling's formula and \eqref{eq:coeff},
\begin{equation}\label{eq:small}
  A_d\sim\sqrt{2\pi d},\qquad
  \norm{h_d}_\beta^2=A_d(\rho/\beta)^d.
\end{equation}
Thus $h_d$ tends to zero in $\F_\beta^2$ for each $\beta>\rho$.
For an integer $K\geq1$ let
\begin{equation}\label{eq:pair}
  b_K=A_{TK}^{-1/(m+n)},\qquad
  B_K(x)=b_K(xh_{nK}+h_{mK}),\quad x\in\C .
\end{equation}
The inner product of $h_{nK}^m$ with $h_{mK}^n$ is
$(TK)!(e/(TK))^{TK}=A_{TK}$. Consequently
\begin{equation}\label{eq:target}
  \ip{(b_Kxh_{nK})^m}{(b_Kh_{mK})^n}=x^m .
\end{equation}
The following lemma identifies all the terms that survive in the
limit. Derivatives with respect to complex parameters will always
mean derivatives in their real and imaginary parts.

\begin{lemma}\label{lem:separate}
Let $P_\lambda$ be polynomials of uniformly bounded degree whose
coefficients are $C^1$ functions of a parameter $\lambda$ in an open
subset of a finite-dimensional real vector space. Set $L=(T+1)^2$ and
\[
 G_N(\lambda,x,u)=P_\lambda+B_N(x)+B_{LN}(u).
\]
For $p>q\geq1$ with $pq\leq T$ we have, as $N\to\infty$,
\begin{equation}\label{eq:limit}
 M_{p,q}(G_N)-M_{p,q}(P_\lambda)\longrightarrow
 \begin{cases}
  x^m+u^m,&(p,q)=(m,n),\\
  0,&(p,q)\ne(m,n).
 \end{cases}
\end{equation}
The convergence holds in $C^1$ on compact parameter sets. On the same
sets $\norm{G_N-P_\lambda}_\beta\to0$ uniformly for every $\beta>\rho$.
\end{lemma}

\begin{proof}
The norm assertion follows from \eqref{eq:small}. Expand $P_\lambda$
in the basis $h_d$. After subtracting $M_{p,q}(P_\lambda)$, each
remaining term is a scalar multiple of
\begin{equation}\label{eq:term}
 \left\langle\prod_{i=1}^p h_{d_i},\prod_{j=1}^q h_{e_j}\right\rangle ,
\end{equation}
with at least one degree from $\{nN,mN,LnN,LmN\}$. The other
degrees come from this set or from a fixed finite set. The scalar
coefficients and their first derivatives are uniformly bounded on
compact parameter sets, since the $b_K$ are bounded.

For \eqref{eq:term} to be nonzero, both sums of degrees must equal
some $D$, necessarily comparable to $N$. Put $v_i=d_i/D$ and
$w_j=e_j/D$. For a probability vector $v$ write
$H(v)=-\sum_i v_i\log v_i$, with $0\log0=0$.
Using $\sum_i d_i\log d_i=D\log D-DH(v)$ and the analogous identity
for $w$, we obtain the exact formula
\begin{equation}\label{eq:entropy}
 \left\langle\prod_{i=1}^p h_{d_i},\prod_{j=1}^q h_{e_j}\right\rangle
 =A_D\exp\left(\frac D2\big(H(v)+H(w)-\log T\big)\right).
\end{equation}
Strict concavity gives
\[
 H(v)+H(w)-\log T\leq\log(pq/T),
\]
with equality precisely when both vectors are uniform. If $pq<T$,
the exponential decay dominates $A_D=O(\sqrt D)$.

Suppose $pq=T$. For each choice of terms in the expansion, the degrees
divided by $N$ tend to elements of $\{0,n,m,Ln,Lm\}$. If two limits
on the same side differ, the corresponding limiting probability vector
is nonuniform. By continuity of $H$, the right side of
\eqref{eq:entropy} is then $O(\sqrt D\,e^{-cD})$ for some $c>0$.
There are only finitely many choices of terms, independently of $N$.

Since $D$ is comparable to $N$, each side contains a new degree.
It remains to consider the case where every degree on the left equals
$aN$ and every degree on the right equals $bN$, with
$a,b\in\{n,m,Ln,Lm\}$. Then $b/a=p/q>1$. If $a$ and $b$ belong to
different pairs, then $b/a\geq Ln/m>T$, whereas $p/q\leq T$.
Thus $p/q=m/n$, which together with $pq=mn$ forces $(p,q)=(m,n)$.
The two surviving terms give exactly \eqref{eq:target} with
$(K,x)=(N,x)$ and $(LN,u)$. The same estimates apply after one
parameter derivative, as only the scalar coefficients depend on
the parameters.
\end{proof}

\subsection*{Simultaneous interpolation}
\begin{proof}[Proof of sufficiency in Theorem~\ref{thm:interpolation}]
Fix $\alpha>1/\sqrt t$, $g\in\J_\alpha(a)$ and $\varepsilon>0$.
We may enlarge $\I$ to include every pair $p>q\geq1$ with $pq\geq t$
by assigning zero to the extra moments. Enumerate the resulting
pairs $(m_s,n_s)$ in nondecreasing order of $T_s=m_sn_s$, breaking
ties arbitrarily. Then $T_s\to\infty$. Choose
\begin{equation}\label{eq:weights}
  1<\kappa<\alpha\sqrt t,\qquad
  \beta_s=\kappa/\sqrt{T_s}.
\end{equation}
In particular, $T_s^{-1/2}<\beta_s<\alpha$ and $\beta_s\to0$.

By \eqref{eq:coeff} a Taylor polynomial $P_0$ of $g$ can be chosen
in $\J_\alpha(a)$ with $\norm{P_0-g}_\alpha<\varepsilon/2$.
We will construct polynomials $P_s$ with the same initial coefficients
which solve the first $s$ equations exactly and satisfy
\begin{equation}\label{eq:increment}
  \norm{P_s-P_{s-1}}_{\beta_s}<2^{-s-1}\varepsilon .
\end{equation}
At each step we retain a polynomial family with an invertible
real Jacobian for the moments already prescribed.

Suppose $P_{s-1}=P_{\lambda_0}$ belongs to a family
$P_\lambda\in\J_\alpha(a)$, $\lambda\in\C^{s-1}$, with
uniformly bounded degree and $C^1$ coefficients. By induction,
\[
  F(\lambda)=
  \big(M_{m_j,n_j}(P_\lambda)-c_{m_j,n_j}\big)_{1\leq j<s}
\]
vanishes at $\lambda_0$ and $DF(\lambda_0)$ is invertible. At the
first step the system is empty and the family consists of $P_0$.

Put $(m,n)=(m_s,n_s)$ and fix $u\in\C$ with
\begin{equation}\label{eq:offset}
 u^m=c_{m,n}-M_{m,n}(P_{\lambda_0})-1.
\end{equation}
By Lemma~\ref{lem:separate} the first $s$ residuals
$\Phi_N(\lambda,x)$ for $G_N=P_\lambda+B_N(x)+B_{LN}(u)$
converge locally in $C^1$ to
\[
 \Phi(\lambda,x)=
 \big(F(\lambda),M_{m,n}(P_\lambda)-c_{m,n}+x^m+u^m\big).
\]
By \eqref{eq:offset}, $\Phi(y_0)=0$ at $y_0=(\lambda_0,1)$.
The matrix $A=D\Phi(y_0)$ is block lower triangular with invertible
diagonal blocks $DF(\lambda_0)$ and $mI_2$. The second pair of
monomials lets us take $x=1$ even if the new residual was already zero.

For large $N$, $\Phi_N$ has a zero $y_N=(\lambda_N,x_N)\to y_0$
with invertible derivative. Indeed, on a small closed ball about
$y_0$ the maps $y\mapsto y-A^{-1}\Phi_N(y)$ have derivative of
norm at most $1/2$. Their displacement of $y_0$ tends to zero,
so they map the ball into itself and their fixed points tend to
$y_0$. The derivative bound also gives invertibility of $D\Phi_N(y_N)$.

By Lemma~\ref{lem:separate} and continuity of $P_\lambda$,
\[
 \norm{G_N(\lambda_N,x_N,u)-P_{\lambda_0}}_{\beta_s}\longrightarrow0.
\]
Choose $N$ so that $P_s=G_N(\lambda_N,x_N,u)$ satisfies
\eqref{eq:increment} and $nN$ exceeds $J$ and the old degree bound.
Retain the family $(\lambda,x)\mapsto G_N(\lambda,x,u)$.

For each $\delta>0$, eventually $\beta_s\leq\delta$, so
$\norm{P_s-P_{s-1}}_\delta\leq\norm{P_s-P_{s-1}}_{\beta_s}$
by \eqref{eq:coeff}. Thus $P_s$ converges in every $\F_\delta^2$
to the same entire function $f$ by continuity of point evaluations.
By \eqref{eq:E}, $f\in\E$. The initial coefficients are preserved
and \eqref{eq:weights} and \eqref{eq:increment} give
$\norm{f-g}_\alpha<\varepsilon$. For each $(p,q)\in\I$,
Lemma~\ref{lem:continuous} with $\delta=1/\sqrt{pq}$ gives
$M_{p,q}(f)=\lim_s M_{p,q}(P_s)=c_{p,q}$.
\end{proof}

\section{Orthogonal powers and rotational symmetries}\label{sec:measures}

\begin{proof}[Proof of Theorem~\ref{thm:approx}]
Let $a$ be the list of the first $J+1$ coefficients of $g$, so $a_0=0$.
Choose a Taylor polynomial of $g$ of order at least $J$ within
$\varepsilon/2$ of $g$. A sufficiently small perturbation by
$xz^N+yz^{2N}$, $N>J$, gives a polynomial $P\in\J_1(a)$ with
$\norm{P-g}<\varepsilon/2$ and $M_{2,1}(P)\ne0$. Indeed, as in
Lemma~\ref{lem:continuous}, the coefficient of $x^2\bar y$ in the moment
is $(2N)!$, so the moment cannot vanish on an open set of parameters.

For $R>0$ consider the bounded continuous function
\[
  \psi_R(w)=w|w|^2e^{-|w|^2/R}.
\]
By dominated convergence $\int\psi_R(P)\dd\gamma\to M_{2,1}(P)$
as $R\to\infty$. Fix $R$ for which the integral is nonzero.
The functional $h\mapsto\int\psi_R(h)\dd\gamma$ is continuous on
$\F^2$ by point evaluation and bounded convergence. Thus there is a
neighborhood of $P$ on which it does not vanish.

Apply Theorem~\ref{thm:interpolation} with all $p>q\geq1$,
$c_{p,q}=0$ and $\alpha=1$. Choose $f\in\E\cap\J_1(a)$ in this
neighborhood with $\norm{f-P}<\varepsilon/2$. The remaining
orthogonality conditions follow from $f(0)=0$ and conjugate symmetry.
If $\zeta\in\T$ and $f_*\gamma$ is invariant under multiplication by
$\zeta$, then
\[
  \int\psi_R(f)\dd\gamma
   =\int\psi_R(\zeta f)\dd\gamma
   =\zeta\int\psi_R(f)\dd\gamma ,
\]
so $\zeta=1$. In particular $f\not\equiv0$. Since $f(0)=0$,
Theorem~\ref{thm:main} implies that $f$ is transcendental.
\end{proof}

\begin{corollary}\label{cor:rotations}
Let $f$ be a transcendental entire function with orthogonal powers
in $\F^2$. The rotational symmetry group
\[
 G_f=\{\zeta\in\T:(\zeta f)_*\gamma=f_*\gamma\}
\]
is finite. The measures $(\zeta f)_*\gamma$, $\zeta\in\T$, include
uncountably many distinct probability measures with the same mixed
moments of all orders. For the functions in Theorem~\ref{thm:approx}
chosen with $G_f=\{1\}$, these measures are pairwise distinct.
\end{corollary}

\begin{proof}
Testing against bounded continuous functions shows that
$\zeta\mapsto(\zeta f)_*\gamma$ is weakly continuous by dominated
convergence. Hence $G_f$ is closed. By Theorem~\ref{thm:main} it is a proper
subgroup of $\T$ and is therefore finite. Two rotations give the same measure
precisely when their quotient lies in $G_f$. Finally, multiplication
by $\zeta$ multiplies the $(p,q)$ moment by $\zeta^{p-q}$, and all
off-diagonal moments vanish.
\end{proof}

\subsection*{Acknowledgments}
This work was partially supported by the National Natural Science
Foundation of China (Grant No.~12271090) and the Jiangsu Provincial
Scientific Research Center of Applied Mathematics (Grant No.~BK20233002).

\subsection*{AI Use Disclosure}
GPT 6.3 Astra was used to assist in developing the construction and proofs
and checking the main results. AI tools were also used for language editing.
The authors take full responsibility for the final manuscript, including
all mathematical arguments and conclusions.

\end{document}